\documentclass[12pt, reqno]{amsart}
\usepackage{amscd,amsmath,amsthm,amssymb,graphics}
\usepackage{amsfonts,amssymb,amscd,amsmath,enumitem,verbatim}
\usepackage[a4paper,top=3cm,left=3cm,right=3cm]{geometry}
\usepackage{todonotes}
\theoremstyle{plain}
\usepackage{orcidlink}
\usepackage{longtable}
\usepackage{bm}
\usepackage{color}
\usepackage{hyperref}
\newtheorem{Theorem}{Theorem}
\newtheorem{Lemma}[Theorem]{Lemma}
\newtheorem{Corollary}[Theorem]{Corollary}
\newtheorem{Proposition}[Theorem]{Proposition}
\newtheorem{Problem}[Theorem]{Problem}
\newtheorem{Conjecture}[Theorem]{Conjecture}

\theoremstyle{definition}
\newtheorem{Definition}[Theorem]{Definition}

\usepackage{graphicx}
\usepackage{algorithm}
\usepackage{algpseudocode}
\usepackage{booktabs}
\usepackage{tabularx}
\usepackage{array}
\algrenewcommand\algorithmicrequire{\textbf{Input:}}
\algrenewcommand\algorithmicensure{\textbf{Output:}}

\newtheorem{innercustomgeneric}{\customgenericname}
\providecommand{\customgenericname}{}
\newcommand{\newcustomtheorem}[2]{%
  \newenvironment{#1}[1]
  {%
   \renewcommand\customgenericname{#2}%
   \renewcommand\theinnercustomgeneric{##1}%
   \innercustomgeneric
  }
  {\endinnercustomgeneric}
}

\newcustomtheorem{customthm}{Theorem}

\title[]{On the non--triviality of the Minkowski spectrum over function fields}

\author[R. Alì]{Rashad Alì}
\address[R. Alì]{Dipartimento di Matematica, Università di Trento, Via Sommarive 14, 38123, Povo (TN), Italy}
\email{rashad.ali@unitn.it}

\author[N. Murru]{Nadir Murru}
\address[N. Murru]{Dipartimento di Matematica, Università di Trento, Via Sommarive 14, 38123, Povo (TN), Italy}
\email{nadir.murru@unitn.it}

\author[F. Pintore]{Federico Pintore}
\address[F. Pintore]{Dipartimento di Matematica, Università di Trento, Via Sommarive 14, 38123, Povo (TN), Italy}
\email{federico.pintore@unitn.it}

\thanks{}

\subjclass[2010]{}

\begin{document}

\begin{abstract}
We investigate the Minkowski spectrum of unimodular lattices over
function fields, i.e., the set of values attained by the multiplicative covering radius. We show that this spectrum is non-trivial for every prime power $q$ and every dimension $d \geq \max\{3,q\}$, proving that \cite[Conjecture 1.36]{Sof25} does not hold. More precisely, we determine the exact value of the Minkowski function for several families of unimodular lattices, identifying also explicit subsets of the Minkowski spectrum in terms of $d$ and $q$.
We also exhibit a counterexample to the conjecture in the case
$d=3$ and $q=4$, showing that the spectrum can be non-trivial
even when $d<q$.
\end{abstract}

\maketitle

\section{Introduction}
Given a full rank $\mathbb{Z}$--lattice $\Lambda$ in $\mathbb{R}^d$, the notion of covering radius plays a fundamental role in the geometry of numbers, as it measures how the lattice covers the whole space. It can be defined as
\[ \sup_{\bm v \in \mathbb R^d} \inf_{\bm \lambda \in \Lambda} \|\bm v - \bm \lambda \|\]
where $\|\cdot\|$ denotes the usual Euclidean norm. This definition can be generalized by considering a compact convex body $\mathcal C \subseteq \mathbb R^d$ in the following way:
\[ \text{CovRad}_\mathcal C(\Lambda) := \min\{ r \in \mathbb R_{\geq 0} : \Lambda + r \mathcal C = \mathbb R^d\}. \]
Hence, the previous definition of the covering radius can be obtained by considering $\mathcal C = \{ \bm v \in \mathbb R^d : \| \bm v \| \leq 1 \}$, i.e., the closed unit ball centered at the origin. This general definition of the covering radius has been extensively studied. Its origins can be dated to the classical work of Minkowski \cite{Min}, which provided the foundations of the geometry of numbers. Some further classical works are due to, e.g., Gritzmann \cite{Gri}, Kannan and Lovàsz \cite{KL88}, Lekkerkerker and Gruber \cite{LG87}, Rogers \cite{Rog1, Rog2}.
More recently, Ordentlich et al. \cite{ORW} improved upper bounds for some covering radii, while Naszódi and Venzin \cite{NV22} focused on the computational problem for determining the covering radius in some cases.

Different notions of covering radius can be obtained by replacing the underlying norm with other functions. A very interesting case is provided by the Minkowski function, which is also called multiplicative covering radius:
\[ \mu(\Lambda) := \sup_{\bm v \in \mathbb R^d} \inf_{\bm \lambda \in \Lambda} N(\bm v - \bm \lambda), \]
where $N(\bm u) := \prod_{i=1}^d |u_i|$ for any $\bm u \in \mathbb R^d$. A classical conjecture attributed to Minkowski asserts that the multiplicative covering radius of any unimodular lattice $\Lambda$ satisfies $\mu(\Lambda)\leq 2^{-d}$, with equality if and only if $\Lambda \in D \mathbb Z^d$, where $D$ is the group of diagonal matrices in $\mathrm{SL}_d(\mathbb{R})$, see, e.g., \cite[Conjecture 1.1]{McM}. Originally established by Minkowski  \cite{Min2} in dimension two, the conjecture was subsequently proved in higher dimensions through the contributions of several authors, including Remak \cite{Rem}, Dyson \cite{Dys}, Skubenko \cite{Sku}, and McMullen \cite{McM}. More recently, Hans-Gill et al. \cite{HG1, HG2} settled dimensions seven and eight, while Kathuria and Raka \cite{KR1, KR2} extended the result to dimensions nine and ten. The conjecture remains open in general for dimensions greater than ten.

The study of lattices admits a natural counterpart in the setting of function fields over finite fields. In particular, Mahler \cite{Mah} developed an analogue of Minkowski's geometry of numbers in the field of formal Laurent series.  More precisely, letting $\mathcal R=\mathbb{F}_q[x]$ and $\mathcal{\widetilde K}=\mathbb{F}_q((x^{-1}))$, one considers full-rank $\mathcal R$--lattices $\Lambda=g \mathcal R^d$ in $\mathcal{\widetilde K}^d$, where $g\in\mathrm{GL}_d(\mathcal{\widetilde K})$. Since Mahler's pioneering work, the geometry of numbers over function fields has been developed in several directions. For instance, Armitage \cite{Arm57,Arm67} investigated products of linear forms and connections with algebraic function fields and the Riemann--Roch theorem. More recently, Roy and Waldschmidt \cite{RW17} extended the theory of parametric geometry of numbers to function fields, while Bagshaw and Kerr \cite{BK25} developed further results on lattices and convex bodies, with applications to counting problems and polynomial congruences. In a different direction, Soffer Aranov and Kim \cite{AK25} employed lattice-theoretic and dynamical methods to investigate Diophantine approximation over function fields, determining the Hausdorff dimension of the set of singular vectors.

Within this framework, a natural question is to investigate function field analogues of classical covering problems. Recently, Soffer Aranov \cite{Sof25} introduced and studied covering radii of lattices over function fields, obtaining several results that reveal substantial differences from the Euclidean setting. More precisely, she obtained an explicit formula for the covering radius with respect to arbitrary convex bodies in terms of the successive minima of a lattice and proved a function field analogue of Woods’ conjecture. Then, she also focused on the Minkowski function in this context, proving that, for every unimodular lattice $\Lambda$, one has $\mu(\Lambda)\leq q^{-d}$, and established that equality always holds in dimension two. Moreover, she formulated the following conjecture (see \cite[Conjecture 1.36]{Sof25}): for every $d\geq 2$, the Minkowski spectrum consists of the single value $q^{-d}$.
Further related studies on multiplicative minima, inhomogeneous approximation, and covering problems over function fields can be found in \cite{BZ19, BSZ20, Sof24, Sof26}.

In this paper, we are able to prove that Conjecture 1.36 in \cite{Sof25} does not hold.  
More precisely, we investigate the Minkowski function for several families of unimodular lattices, obtaining both upper bounds and exact formulas. 

In Theorem \ref{thm:main1}, we first establish a general upper bound for the Minkowski function of unimodular lattices of the form
\[
\Lambda_\theta=
\begin{pmatrix}
I_{d-1} & \boldsymbol{\theta}\\
\mathbf{0} & 1
\end{pmatrix}\mathcal R^d,
\]
where $\boldsymbol{\theta}=(\theta_1,\ldots,\theta_{d-1})^t$ and $\theta_i\in x^{-m}\mathcal O^\times$ for some integer $m\geq 1$, with $\mathcal O$ denoting the valuation ring of $\widetilde{\mathcal K}$ and $\mathcal O^\times$ its group of units. More precisely, we prove that
$\mu(\Lambda_\theta)\leq
q^{-\left(d+\sum_{j=1}^{m}\left\lfloor\frac{d-1}{q^j}\right\rfloor\right)}.$

Then, in Theorem \ref{thm:main2}, for every integer $m\geq 1$, we determine the Minkowski function of the lattices $\Lambda_m$ of full rank $d > q$ generated by
\[
\begin{pmatrix}
I_{d-1}&x^{-m}\mathbf 1\\
\mathbf 0&1
\end{pmatrix},
\]
proving that $\mu(\Lambda_m)=q^{-\left(d+\sum_{j=1}^{m}\left\lfloor\frac{d-1}{q^j}\right\rfloor\right)}.$
This provides explicit counterexamples to Conjecture 1.36 for every $d>q$. Moreover, by constructing a different family of lattices, we show that the conjecture also fails when $d=q\geq 3$, see Theorem \ref{thm:main3}. As a consequence, the Minkowski spectrum is not trivial in higher dimensions. In fact, we also prove that the Minkowski spectrum contains at least $\lfloor(d-1)/q\rfloor+1$ distinct values, see Corollary \ref{cor:spectrum}. Finally, in Section \ref{sec:spec}, we present some examples and discuss some special cases, where we show that the spectrum can be non-trivial even when $d<q$.

\section{Preliminaries and notation}

Given a finite field $\mathbb F_q$ with characteristic $p$, we define $\mathcal R := \mathbb F_q[x]$ the ring of polynomials with coefficients in $\mathbb F_q$ and $\mathcal K := \mathbb F_q(x)$ its field of fractions, i.e., the field of rational functions over $\mathbb F_q$. We can complete $\mathcal K$ using the following ultrametric norm:
\[ \left| \frac{f}{g} \right| := \begin{cases}  q^{\deg f - \deg g}, \quad f\not=0 \cr 0 \quad f=0 \end{cases} \]
for all $f, g\in \mathcal R$, $g \not=0$. The completion of $\mathcal K$, i.e., the field of Laurent series, will be denoted by 
$$\mathcal{\widetilde K} = \mathbb F_q((x^{-1})) = \left\{ \sum_{n = -N}^\infty a_n x^{-n}: a_n \in \mathbb F_q, N \in \mathbb Z \right\}.$$
The maximal order of $\mathcal{\widetilde K}$ is
\[ \mathcal O := \{ f \in \mathcal{\widetilde K} : |f| \leq 1 \} = \{ f \in \mathcal{\widetilde K} : \deg f \leq 0 \} \]
and its group of units is given by the elements with norm 1 (or equivalently with degree 0). Given $z \in \mathcal{\widetilde K}$, we can always write in a unique way
\[ z = \{z\} + \lfloor z \rfloor \]
where $\{z\} \in x^{-1}\mathcal O$ is the fractional part and $\lfloor z \rfloor \in \mathcal R$ is the integer part.

We can define a lattice in $\mathcal{\widetilde K}^d$ as
\[ \Lambda := \{ a_1 \bm v_1 + \ldots + a_r \bm v_r : a_i \in \mathcal R \} \]
for $\bm v_1, \ldots, \bm v_r \in \mathcal{\widetilde K}^d$ linearly independent vectors and $r$ is the rank. In the following, we focus on full rank lattices where $r = d$ and we can also write $\Lambda = g \mathcal R^d$ where $g$ is an invertible $d \times d$ matrix whose columns form a basis of the lattice. Let $G$ be the group of matrices
$g\in\mathrm{GL}_d(\mathcal{\widetilde K})$ satisfying
$|\det g|=1$, and let $\Gamma=\mathrm{GL}_d(\mathcal R)$.
Then
\[
    \mathcal L_d:=G/\Gamma
\]
can be identified with the space of full-rank unimodular
lattices in $\mathcal{\widetilde K^d}$ via the map
\[
    g\Gamma\longmapsto gR^d.
\]

Moreover, if we consider the group $\text{SL}_d(\mathcal{\widetilde K})$ of invertible matrices with determinant $\pm 1$ and its subgroup $\Gamma = \text{SL}_d(\mathcal{\widetilde R})$, then
\[ \mathcal L_d := \text{SL}_d(\mathcal{\widetilde K})/\Gamma \]
can be identified with the space of full-rank unimodular lattices in $\widetilde{\mathcal K}^d$ through
\[ g\Gamma\longmapsto g\mathcal R^d.  \]

In \cite{Sof25}, the author studied the Minkowski function in function fields and the corresponding Minkowski spectrum.  

\begin{Definition}
Consider the function 
$$N: \mathcal{\widetilde K}^d \rightarrow \mathbb R_+, \quad N(\bm z) = \prod_{i=1}^d |z_i|.$$
For $\Lambda\in\mathcal L_d$, we define the Minkowski function as
\[ \mu(\Lambda) := \sup_{\bm z \in \mathcal{\widetilde K}^d} \inf_{\bm\lambda \in \Lambda} N(\bm z - \bm \lambda) \]
and the corresponding Minkowski spectrum is
\[ \mathcal S_{d,q} = \{ \mu(\Lambda) : \Lambda \in \mathcal{L}_d \}  \]
for $d \geq 2$.
\end{Definition}

In \cite{Sof25}, the author proved that for every $\Lambda \in \mathcal L_{d}$, then $\mu(\Lambda) \leq q^{-d}$ and $\mathcal S_{2,q} = \{ q^{-2} \}$. Moreover, it has been conjectured that $q^{-d}$ is the only value assumed by the Minkowski function for all the dimensions.

\begin{Conjecture}\label{conj}\cite[Conjecture 1.36]{Sof25}
For every $d \geq 2$, then $\mathcal S_{d,q} = \{ q^{-d} \}$.
\end{Conjecture}

In the following sections, we show that Conjecture~\ref{conj} is false, computing the exact value of the Minkowski function for several families of lattices.

\section{Auxiliary results}
In this section, we collect some results that will be exploited for proving the main theorems.
The next lemma shows that, in order to provide an upper bound to the Minkowski function for some lattices, it is essentially sufficient to consider vectors in $(x^{-1} \mathcal O)^d$ rather than in the whole space $\mathcal{\widetilde  K}^d$.

\begin{Lemma}\label{lemma:red-u}
Let $\Lambda$ be the unimodular lattice defined by the $d \times d$ matrix
\[ \begin{pmatrix} I_{d-1} & \bm \theta \cr \mathbf{0} & 1 \end{pmatrix} \]
with $\bm \theta \in \mathcal{\widetilde K}^{d-1}$. For every $\bm z \in \mathcal{\widetilde K}^{d}$, there exists $\bm \lambda_0 \in \Lambda$ such that $\bm u = \bm z - \bm \lambda_0 \in (x^{-1}\mathcal O)^d$ and
\[ \inf_{\bm \lambda \in \Lambda} N(\bm z - \bm\lambda) = \inf_{\bm\lambda \in \Lambda} N(\bm u - \bm\lambda). \]
\end{Lemma}
\begin{proof}
Let us consider $s_d \in \mathcal R$ and $u_d \in x^{-1}\mathcal O$ such that $z_d = s_d + u_d$. Then, for every $1 \leq i < d$, we define $s_i \in \mathcal R$ and $u_i \in x^{-1}\mathcal O$ such that
\[ z_i - \theta_i s_d = s_i + u_i. \]
The following vector
\[ \bm \lambda_0 = (s_1 + \theta_1 s_d, \ldots, s_{d-1} + \theta_{d-1} s_d, s_d) \]
is an element of the lattice $\Lambda$ for which we have $\bm z - \bm \lambda_0 = \bm u \in (x^{-1}\mathcal O)^d$. Moreover, $\bm\lambda\mapsto\bm\lambda-\bm\lambda_0$ is a bijection of the lattice and consequently
\[ \inf_{\bm\lambda \in \Lambda} N(\bm z - \bm \lambda) = \inf_{\bm\lambda \in \Lambda} N((\bm z - \bm \lambda_0) - (\bm \lambda - \bm \lambda_0)) = \inf_{\bm\lambda \in \Lambda} N(\bm u - \bm \lambda). \]
\end{proof}

The following two lemmas provide bounds on the number of elements in $x^{-1} \mathcal O$ sharing the same first \(j\) coefficients. The first lemma provides a lower bound that holds simultaneously for all $1 \leq j \leq m$, for a given integer $m$, while the second establishes an upper bound for a suitably constructed collection of such elements.

\begin{Lemma} \label{lemma:Cj}
Given any $y_0, \ldots, y_{d-1} \in x^{-1}\mathcal O$, there exists $b = \sum_{i=1}^m b_i x^{-i}$, with $b_i \in \mathbb F_q$, such that
\[ C_j(b) := |\{ 0 \leq i \leq d-1 : y_i - b \in x^{-(j+1)}\mathcal O \}| \geq \lceil \frac{d}{q^j} \rceil \]
for every $1 \leq j \leq m$.
\end{Lemma}
\begin{proof}
For any element $b \in x^{-1} \mathcal O$ with $\deg b \geq -m$, we always have $C_0(b) = d$ and we can also write $b = \sum_{i=1}^m b_i x^{-i}$ with $b_i \in \mathbb F_q$.

By the pigeonhole principle, there exist at least $\lceil \frac{d}{q} \rceil$ elements among $y_0, \ldots, y_{d-1}$ with the same coefficient of $x^{-1}$ and we set $b_1$ equal to such a coefficient. In this way, there are at least $\lceil \frac{d}{q} \rceil$ elements $y_i$ such that $y_i - b \in x^{-2}\mathcal O$.

Then, among these elements $y_i$, there are at least $\lceil \frac{d}{q^2} \rceil$ elements with the same coefficient of $x^{-2}$ and we set $b_2$ equal to this coefficient. Thus, we have that there are at least $\lceil \frac{d}{q^2} \rceil$ elements $y_i$ such that $y_i - b \in x^{-3}\mathcal O$.

Continuing this construction for the coefficients $b_i$, we obtain $b \in x^{-1}\mathcal O$ with $\deg b \geq -m$ such that
\[ C_j(b) = |\{ 0 \leq i \leq d-1 : y_i - b \in x^{-(j+1)}\mathcal O \}| \geq \left\lceil \frac{d}{q^j} \right\rceil \]
for every $1 \leq j \leq m$. 
\end{proof}

\begin{Lemma} \label{lemma:Cj2}
There exist $a_0,\ldots,a_{d-1}\in x^{-1}\mathcal O$,
with $a_0=0$ and $x^ma_i\in \mathcal R$ for every $0<i<d$,
such that
\begin{equation*}
 |\{0\le k<d:a_k-b\in x^{-(j+1)}\mathcal O\}|
 \le\left\lceil\frac d{q^j}\right\rceil
\end{equation*}
for every $b = \sum_{i=1}^m b_i x^{-i}$, with $b_i \in \mathbb F_q$, and $1 \leq j \leq m$. Moreover,
\[|\left\{0\le k<d:
a_k\in x^{-(j+1)}\mathcal O\right\}|=
\left\lceil\frac{d}{q^j}\right\rceil.
\]
\end{Lemma}
\begin{proof}
We construct the coefficients of $a_0,\ldots,a_{d-1}$ in their power series expansion distributing them as uniformly as possible.

First, for each $a_k$, with $0 \leq k < d$, we choose its coefficients of $x^{-1}$ in such a way that every element of $\mathbb F_q$ occurs as a coefficient at most $\lceil \frac{d}{q} \rceil$ times. We also choose the coefficient $0$ for exactly $\lceil d/q\rceil$ elements, including $a_0$. 
In this way, for every $b = \sum_{i=1}^m b_i x^{-i}$, with $b_i \in \mathbb F_q$, we have
\begin{equation*}
 |\{0\le k<d:a_k-b\in x^{-2}\mathcal O\}|
 \le\left\lceil\frac{d}{q}\right\rceil.
\end{equation*}
Similarly, among the elements having the same coefficient of $x^{-1}$, we distribute the coefficients of $x^{-2}$ as uniformly
as possible among the $q$ elements
of $\mathbb F_q$. Thus, every pair of initial coefficients
appears at most \(\left\lceil\frac{\lceil d/q\rceil}{q}
\right\rceil=
\left\lceil\frac{d}{q^2}\right\rceil\) times. In this way, we have
\begin{equation*}
 |\{0\le k<d:a_k-b\in x^{-3}\mathcal O\}|
 \le\left\lceil\frac d{q^2}\right\rceil
\end{equation*}
Continuing this construction up to the coefficient of $x^{-m}$, we obtain the elements $a_0,\ldots,a_{d-1}$ and the proof is complete.
\end{proof}

Let $\Lambda_1 \subseteq \widetilde K^{d_1}$ and
$\Lambda_2 \subseteq \widetilde K^{d_2}$ be two lattices, their direct sum is defined as
\[
\Lambda_1 \oplus \Lambda_2=\{(\bm \lambda_1,\bm \lambda_2):
\bm \lambda_1\in\Lambda_1,\,\bm \lambda_2\in\Lambda_2\}
\subseteq \widetilde K^{d_1+d_2}.
\]
The following lemma shows that the direct sum of two full-rank lattices is again a full-rank lattice and the Minkowski function is multiplicative.

\begin{Lemma} \label{lem:direct-sum}
Let $\Lambda_1=B_1\mathcal R^{d_1}$ and
$\Lambda_2=B_2\mathcal R^{d_2}$ be full-rank lattices. Then
$\Lambda_1\oplus\Lambda_2$ is a full-rank lattice generated by
$B_1\oplus B_2$ and
\begin{equation*}
\mu(\Lambda_1\oplus\Lambda_2)=\mu(\Lambda_1)\mu(\Lambda_2).
\end{equation*}
\end{Lemma}
\begin{proof}
By definition, we have
\[\Lambda_1\oplus\Lambda_2=(B_1\oplus B_2)\mathcal R^{d_1+d_2},
\]
where
\[B_1\oplus B_2:=\begin{pmatrix}B_1 & 0\\0 & B_2\end{pmatrix}.\]
Since $B_1$ and $B_2$ are invertible, the matrix
$B_1\oplus B_2$ is also invertible. Hence,
$\Lambda_1\oplus\Lambda_2$ is a full-rank lattice
generated by $B_1\oplus B_2$.
For every $\bm z=(\bm z_1,\bm z_2)\in\widetilde K^{d_1+d_2}$, we have
\begin{align*}
&\inf_{\bm\lambda\in\Lambda_1\oplus\Lambda_2}
N(\bm z-\bm\lambda) =
\left(
\inf_{\bm\lambda_1\in\Lambda_1}
N(\bm z_1-\bm\lambda_1)
\right)
\left(
\inf_{\bm\lambda_2\in\Lambda_2}
N(\bm z_2-\bm\lambda_2)
\right).
\end{align*}
since the two factors are nonnegative and the choices
of $\bm\lambda_1$ and $\bm\lambda_2$ are independent. Moreover,
\begin{align*}
\mu(\Lambda_1\oplus\Lambda_2)
&=
\sup_{\bm z_1,\bm z_2}
\left(
\inf_{\bm\lambda_1\in\Lambda_1}
N(\bm z_1-\bm\lambda_1)
\right)
\left(
\inf_{\bm\lambda_2\in\Lambda_2}
N(\bm z_2-\bm\lambda_2)
\right)\\
&=
\left(
\sup_{\bm z_1}
\inf_{\bm\lambda_1\in\Lambda_1}
N(\bm z_1-\bm\lambda_1)
\right)
\left(
\sup_{\bm z_2}
\inf_{\bm\lambda_2\in\Lambda_2}
N(\bm z_2-\bm\lambda_2)
\right)\\
&=\mu(\Lambda_1)\mu(\Lambda_2),
\end{align*}
which completes the proof.
\end{proof}

\section{Main results}
We recall that Conjecture \ref{conj} (i.e., Conjecture 1.36 in \cite{Sof25}) states that, for every $d\geq 2$, the Minkowski spectrum of unimodular lattices with dimension $d$ is given by $\{q^{-d}\}$. In the next theorem, we prove that, for every $q$ and $d$, there exist unimodular lattices with Minkowski function $\leq q^{-(d + \sum_{j=1}^m \lfloor \frac{d-1}{q^j} \rfloor)}$. In particular, when $d > q$, Theorem \ref{thm:main1} provides infinitely many unimodular lattices whose Minkowski spectrum must contain values less than $q^{-d}$. Moreover, Theorem \ref{thm:main2} exhibits lattices with Minkowski function equals to $q^{-(d + \sum_{j=1}^m \lfloor \frac{d-1}{q^j} \rfloor)}$. Finally, Theorem \ref{thm:main3} addresses the case $d=q$, proving that for every $q\geq 3$ there exist unimodular lattices $\Lambda$ such that $\mu(\Lambda) = q^{-(d+1)}$. 

\begin{Theorem}\label{thm:main1}
Let $\Lambda_\theta$ be the unimodular lattice defined by the $d \times d$ matrix
\[ \begin{pmatrix} I_{d-1} & \bm \theta \cr \mathbf{0} & 1 \end{pmatrix} \]
where $\bm\theta = (\theta_1, \ldots, \theta_{d-1})^t$ with $\theta_i = x^{-m} \eta_i \in x^{-m} \mathcal O^\times$ for $m \geq 1$ integer and every $1 \leq i < d$, then
\[ \mu(\Lambda_\theta) \leq q^{-(d + \sum_{j=1}^m \lfloor \frac{d-1}{q^j} \rfloor)}. \]
\end{Theorem}
\begin{proof}
In order to prove that $\mu(\Lambda_\theta) \leq q^{-(d + \sum_{j=1}^m \lfloor \frac{d-1}{q^j} \rfloor)}$, by Lemma \ref{lemma:red-u}, it is sufficient to show that for every $\bm u \in (x^{-1}\mathcal O)^d$ there exists $\bm \lambda \in \Lambda_\theta$ such that $N(\bm u - \bm \lambda) \leq q^{-(d + \sum_{j=1}^m \lfloor \frac{d-1}{q^j} \rfloor)}$.

Let us consider $y_0 = 0$, $y_i = \eta_i^{-1} u_i \in x^{-1} \mathcal O$, for every $1 \leq i < d$, and $b\in x^{-1}\mathcal O$ such that $x^mb\in \mathcal R$. The following vector
\[ \bm \lambda_0 = (\theta_1 x^m b, \ldots, \theta_{d-1}x^mb, x^mb) = (\eta_1 b, \ldots, \eta_{d-1} b, x^m b) \]
is an element of the lattice $\Lambda_\theta$.
For every $z \in x^{-1}\mathcal O$, we define
\[ \tau_m(z) := \max \{ \deg(z), -m-1 \} \]
so that $\tau_m(0) = -m-1$ and $|z| \leq q^{\tau_m(z)}$. We have that 
\[ N(\bm u - \bm \lambda_0) \leq q^{m + \sum_{i=0}^{d-1} \tau_m(y_i-b)}. \]
Indeed,
\[ |u_i - \eta_i b| = |y_i - b| \leq q^{\tau_m(y_i - b)} \]
for every $1 \leq i < d$. Moreover, we have
\[ |u_d - x^m b| = \begin{cases}  |u_d| \leq q^{-1} = q^{m + \tau_m(b)}, \quad \text{if $b=0$} \cr |x^m b| = q^{m + \deg b} \leq q^{m + \tau_m(b)}, \quad \text{if $b \not=0$} \end{cases}. \]

By Lemma \ref{lemma:Cj}, there exists $b$ such that $C_j(b) \geq \lceil \frac{d}{q^j} \rceil$, for every $1 \leq j \leq m$. Since
\[ \sum_{i=0}^{d-1} \tau_m(y_i - b) = - d - \sum_{j=1}^m C_j(b) \]
we obtain
\[ N(\bm u - \bm \lambda_0) \leq q^{m - d - \sum_{j=1}^m \lceil \frac{d}{q^j} \rceil} = q^{- (d + \sum_{j=1}^m(\lceil \frac{d}{q^j} \rceil -1))} = q^{-(d + \sum_{j=1}^m \lfloor \frac{d-1}{q^j}\rfloor)}. \]
\end{proof}

\begin{Theorem}\label{thm:main2}
Let $\Lambda_m$ be the unimodular lattice defined by the $d \times d$ matrix
\[ \begin{pmatrix} I_{d-1} & x^{-m} \mathbf{1} \cr \mathbf{0} & 1 \end{pmatrix}\]
for $m \geq 1$ integer, then
\[  \mu(\Lambda_m) =q^{-(d + \sum_{j=1}^m \lfloor \frac{d-1}{q^j} \rfloor)}. \]
\begin{proof}
By Theorem \ref{thm:main1}, we know that $\mu(\Lambda_m) \leq q^{-(d + \sum_{j=1}^m \lfloor \frac{d-1}{q^j} \rfloor)}$. In the following, we prove that there exists a vector $\bm u \in \widetilde K^d$ such that $N(\bm u) = q^{-(d + \sum_{j=1}^m \lfloor \frac{d-1}{q^j} \rfloor)}$ and $\bm 0$ is the element of the lattice closest to $\bm u$.

Let $\bm u, \bm c \in \widetilde K^d$ be defined as
\[ \bm u = (a_1 + x^{-(m+1)}, \ldots, a_{d-1} + x^{-(m+1)}, x^{-1}), \quad \bm c = (x^{-m}c, \ldots, x^{-m}c, c) \]
where $a_0, a_1, \ldots, a_{d-1}$ are the elements constructed as in Lemma \ref{lemma:Cj2} and $c \in \mathcal R$ with $\deg c < m$.
For each $0\le k<d$, let $\ell_k(c)$ be the number of consecutive initial coefficients that coincide in $a_k$ and $X^{-m}c$, truncated at $m$, i.e.
\[
\ell_k(c)=|\left\{1\le j\le m: a_k-x^{-m}c \in x^{-(j+1)}\mathcal O\right\}|, \quad 0\le\ell_k(c)\le m.
\]
Thus, we have
\[ |u_i - x^{-m}c| = q^{-(\ell_i(c)+1)}, \quad |x^{-1}-c| = q^{m-1 - \ell_0(c)}, \]
with $1 \leq i < d$ and consequently
\[ N(\bm u - \bm c) = q^{m - d- \sum_{k=0}^{d-1}\ell_k(c)}.  \]
By Lemma \ref{lemma:Cj2}, we obtain
\[ \sum_{k=0}^{d-1} \ell_k(c) \leq \sum_{j=1}^{m} \left\lceil \frac{d}{q^j}\right\rceil \]
and therefore
\begin{equation}\label{eq:disuc} N(\bm u - \bm c) \geq N(\bm u) \end{equation}
where
\[ N(\bm u) = q^{m-d-\sum_{j=1}^m \lceil d/q^j \rceil} = q^{-(d + \sum_{j=1}^m \lfloor \frac{d-1}{q^j} \rfloor)}. \]
Now, we will prove that $N(\bm u) \leq N(\bm u - \bm \lambda)$ for every $\lambda \in \Lambda_m$.

Let us consider a general element of $\Lambda_m$ written as
\[  \bm \lambda = (s_1 + x^{-m}c, \ldots, s_{d-1} + x^{-m} c, c) \]
where $s_1, \ldots, s_{d-1}, c \in \mathcal R$. We can also consider 
\[ c = c_0 + x^m h \]
with $\deg c_0 < m$ and $h \in \mathcal R$. Hence,
\[ |u_i - s_i -x^{-m}c| \geq |u_i - x^{-m}c_0|, \quad |x^{-1} -c| \geq |x^{-1} - c_0| \]
for every $1 \leq i < d$. Defining $\bm c_0 = (x^{-m}c_0, \ldots, x^{-m}c_0,c_0)$, we have
\[ N(\bm u - \bm \lambda) \geq N(\bm u - \bm c_0) \geq N(\bm u), \]
where the last inequality follows by \eqref{eq:disuc}.
\end{proof}
\end{Theorem}

The following corollary shows that, for every dimension $d$, the Minkowski spectrum contains at least $\lfloor (d-1)/q\rfloor+1$ distinct values. In particular, for $d>q$, the Minkowski spectrum contains values strictly smaller than $q^{-d}$.

\begin{Corollary}\label{cor:spectrum}
For every $d \geq 2$, we have 
\[ \{ q^{-(d+k)} : 0 \leq k \leq \lfloor \frac{d-1}{q} \rfloor  \} \subseteq \mathcal S_{d,q}.\]
\end{Corollary}
\begin{proof}
We know that $\mu(\mathcal R^d) = q^{-d}$. For every $1 \leq k \leq \lfloor \frac{d-1}{q} \rfloor$, we consider the lattice $\Lambda_1$ generated by
\[ \begin{pmatrix} I_{r-1} & \bm \theta \cr \bm 0 & 1  \end{pmatrix}, \]
where $r = qk + 1 \leq d$ and $\bm \theta = (x^{-1}, \ldots, x^{-1})$. By Theorem \ref{thm:main2}, we have
\[ \mu(\Lambda_1) = q^{-(r + \lfloor \frac{r-1}{q} \rfloor)} = q^{-(r+k)}. \]
Then, by Lemma \ref{lem:direct-sum}, we obtain
\[ \mu(\Lambda_1 \oplus \mathcal R^{d-r}) = \mu(\Lambda_1) \mu(\mathcal R^{d-r}) = q^{-(r+k)} \cdot q^{-(d-r)} = q^{-(d+k)}, \]
where $\Lambda_1 \oplus \mathcal R^{d-r}$ is an unimodular lattice with dimension $d$. 
\end{proof}

\begin{Theorem}\label{thm:main3}
For every $q \geq 3$, let $d=q$ and consider the unimodular lattice $\Lambda_\theta$ generated by
\[ \begin{pmatrix} I_{d-1} & \bm \theta \cr \bm 0 & 1 \end{pmatrix} \]
with $\bm \theta = (x^{-1}+x^{-2}, x^{-1}+x^{-3}, x^{-1}, \ldots, x^{-1})$. Then $\mu(\Lambda_\theta) = q^{-(d+1)}$.
\end{Theorem}
\begin{proof}
For $c \in \mathcal R$, let us define
\[ \bm \lambda(c) := (\{\theta_1 c\}, \ldots, \{\theta_{d-1}c\}, c) \]
which is an element of the lattice since it is obtained by
\[ \begin{pmatrix} I_{d-1} & \bm \theta \cr \bm 0 & 1 \end{pmatrix} \begin{pmatrix} -\lfloor \theta_1 c \rfloor \cr \vdots \cr -\lfloor \theta_{d-1}c \rfloor \cr c \end{pmatrix}. \]
In order to prove that $\mu(\Lambda_\theta) \leq q^{-(d+1)}$, by Lemma \ref{lemma:red-u}, it is sufficient to consider vectors $\bm u \in (x^{-1}\mathcal O)^d$, instead of $\bm z \in \mathcal{\widetilde K}^d$. Then, we have
\[  \inf_{\bm \lambda \in \Lambda_\theta} N(\bm u - \bm \lambda) = \inf_{c \in \mathcal R} N(\bm u - \bm \lambda(c)). \]
Indeed, an element of the lattice can be written as
\[ \bm \lambda = (a_1 + \theta_1 c, \ldots, a_{d-1} + \theta_{d-1}c, c) \]
for $a_i, c \in \mathcal R$, $i=1, \ldots, d-1$ and we can observe that
\[ |u_i - \lambda_i| = |u_i - (a_i + \theta_i c)| = |(u_i - \{\theta_i c\}) - (a_i + \lfloor \theta_i c \rfloor) | \geq |u_i - \{\theta_i c\}|, \]
since $u_i - \{\theta_ic\}\in x^{-1}\mathcal O$ and $a_i + \lfloor \theta_ic \rfloor \in \mathcal R$. Moreover, we have
\begin{equation} \label{eq:inf3}
\inf_{c \in \mathcal R} N(\bm u - \bm \lambda(c)) = \inf_{\substack{c\in R\\ \deg c<3}} N(\bm u - \bm\lambda(c)). \end{equation}
Indeed, given $c \in \mathcal R$, we can consider $c = a x^3 + c_0$, with $a, c_0 \in \mathcal R$, $\deg c_0 < 3$ and assume $a\not=0$. For all $i = 1, \ldots, d-1$, $\theta_ix^3 \in \mathcal R$ and consequently $\{\theta_i c\} = \{\theta_i c_0\}$. Moreover, using that $|u_d| \leq q^{-1}$, $|c_0| \leq q^2$, $|x^3 a| \geq q^3$, we also have
\[ |u_d - c| = |u_d - a x^3 - c_0| = |ax^3| > |u_d-c_0|, \]
i.e.
\[ N(\bm u - \bm \lambda(c)) \geq N(\bm u - \bm \lambda(c_0)) \]
where the equality holds when $a=0$.

Now, assume that $u_i$ and $\{ \theta_i c_0 \}$ agree in the first $k_i$ coefficients of their expansion, i.e. $|u-\{\theta_ic_0\}| \leq q^{-(k_i+1)}$ and define $k:= \sum_{i=1}^{d-1} k_i$.
If $c\neq 0$, we have
\[
    N(\bm u-\bm\lambda(c))\leq q^{\deg c-(d-1)-k}.
\]
If $c=0$, we have instead
\[
    N(\bm u)\leq q^{-d-k}.
\]
Thus, it is sufficient to find either $c\neq 0$ such that
$k\geq\deg c+2$, or $c=0$ such that $k\geq 1$.
Let us consider
\[ u_1 = \alpha_1 x^{-1} + \beta_1 x^{-2} + \ldots, \quad u_2 = \alpha_2 x^{-1} + \beta_2 x^{-2}+ \ldots, \quad u_i = \alpha_i x^{-1} + \ldots, \]
for $3 \leq i < d$. Since $q = d$, among the $q+1$ elements $\alpha_1, \ldots, \alpha_{d-1}, \beta_1, \alpha_1 - \beta_2$ of $\mathbb F_q$, there exists a value $\gamma$ occurring at least twice. Then, we can have the following cases:
\begin{itemize}
\item if $\gamma = \alpha_1$ and $\beta_2=0$, then take $c_0 = \alpha_2$ in order to have $k \geq 2$;
\item if $\gamma = \alpha_1$ and $\beta_2 \not=0$, then take $c_0 = \alpha_1$ in order to have $k \geq 2$;
\item if $\gamma\not=\alpha_1$ and $\gamma = \alpha_2$, then take $c_0 = \alpha_2 + (\alpha_1-\alpha_2)x$ in order to have $k \geq 3$;
\item if $\gamma\not=\alpha_1, \alpha_2$, then take $c_0 = \gamma + (\alpha_1 - \gamma)x + (\alpha_2 - \gamma)x^2$ in order to have $k \geq 4$.

\end{itemize}

Now, we will prove that $\mu(\Lambda_\theta) \geq q^{-(d+1)}$. Let $\upsilon_1, \ldots, \upsilon_{d-1} \in \mathbb F_q \setminus \{0,1\}$ be pairwise distinct elements and consider
\[ \bm u = (x^{-2}+ x^{-3}, x^{-1}+x^{-4}, \upsilon_3 x^{-1} + x^{-2}, \ldots, \upsilon_{d-1} x^{-1} + x^{-2}, x^{-1}). \]
By \eqref{eq:inf3}, it is sufficient to prove that
\[ N(\bm u - \bm \lambda(c)) \geq q^{-(d+1)} \]
for every $c = \gamma_0 + \gamma_1 x + \gamma_2 x^2 \in \mathcal R$. If $c=0$, we immediately get
\[ N(\bm u) = q^{-(d+1)}. \]
Let us consider now $c \not=0$ and by the definition of $\bm \lambda(c)$ we have 
\[ \bm \lambda(c) = ((\gamma_0+\gamma_1)x^{-1} + \gamma_0 x^{-2}, (\gamma_0+\gamma_2)x^{-1}+\gamma_1x^{-2}+\gamma_0x^{-3}, \gamma_0x^{-1}, \ldots,\gamma_0x^{-1}, c  ).  \]
Thus, we have
\[ |u_d - c| = q^{\deg c} \]
and
\[ u_i - \{\theta_ic\} = (\upsilon_i - \gamma_0)x^{-1} + x^{-2} \]
for $3\leq i < d$. Considering that $\upsilon_i$ are all distinct, at most one of the above differences can have absolute value $q^{-2}$ and all the other ones have absolute value $q^{-1}$. Consequently,
\[ \prod_{i=3}^{d-1} |u_i - \{\theta_ic\}| \geq q^{-(d-2)} \]
and we have
\[ \prod_{i=3}^{d-1} |u_i - \{\theta_ic\}| = q^{-(d-3)} \]
when $\gamma_0 \in \{0,1\}$, where an empty product is understood to be $1$.
Then, we can have the following cases:
\begin{itemize}
\item If $\gamma_1 \not=0$, then
\[ |u_1 - \{\theta_1 c\}| \begin{cases} = q^{-3}, \quad \text{if $\gamma_0=1$ and $\gamma_1 = -1$} \cr \geq q^{-2}, \quad \text{otherwise} \end{cases}, \quad |u_2 - \{\theta_2c\}| \geq q^{-2} \]
In the case where $\gamma_0=1$ and $\gamma_1=-1$, we also have $|u_i - \{\theta_ic\}| = q^{-1}$ for all $3 \leq i < d$. Therefore, in either case,
\[|u_1-\{\theta_1 c\}|\prod_{i=3}^{d-1}|u_i-\{\theta_ic\}|\geq q^{-d} 
\]
and we conclude that
\[N(\bm u-\bm \lambda(c))\geq q^{\deg c}q^{-2}q^{-d}\geq q^{-(d+1)}.
\]
\item If $\gamma_1 = 0$ and $\gamma_2\not=0$, then
\[ |u_2 - \{\theta_2c\}| \geq q^{-4}. \]
Moreover, if $\gamma_0=0$, then
$|u_1-\{\theta_1 c\}|=q^{-2}$ and
all the factors with $i\ge3$ equal $q^{-1}$.
If $\gamma_0\ne0$, then $|u_1-\{\theta_1 c\}|=q^{-1}$ and at most one of the remaining factors equals $q^{-2}$.
Thus, in both cases,
\[|u_1-\{\theta_1c\}| \prod_{i=3}^{d-1}|u_i-\{\theta_ic\}|
\ge q^{-(d-1)}.
\]
Consequently,
\[
N(\bm u-\bm \lambda(c)) \geq q^2q^{-4}q^{-(d-1)}
=q^{-(d+1)}.
\]
\item If $\gamma_1 = \gamma_2 = 0$, then we have $c= c_0 \in \mathbb F_q^\times$ and therefore $|u_d-c|=1$. If $\gamma_0=1$, then
\[|u_1-\{\theta_1 c\}|=q^{-1}, \quad |u_2-\{\theta_2c\}|=q^{-3},
\]
while all the remaining factors equal $q^{-1}$.
Hence
\[N(\bm u-\bm \lambda(c))=q^{-(d+1)}.\]
If $\gamma_0\ne1$, then
\[|u_1-\{\theta_1 c\}|=|u_2-\{\theta_2c\}|=q^{-1}.
\]
Using again the fact that at most one of
the remaining factors can equal $q^{-2}$,
we obtain
\[N(\bm u-\bm \lambda(c))\ge q^{-2}q^{-(d-2)}=q^{-d}>q^{-(d+1)}.
\]
\end{itemize}
Therefore, for every $c \in \mathcal R$ of degree
less than $3$, including $c=0$, we have
\[N(\bm u-\bm \lambda(c))\ge q^{-(d+1)}.
\]
\end{proof}

\section{Some special cases} \label{sec:spec}

In this section, we discuss some special cases of the results established in the previous section. Moreover, we show that Corollary \ref{cor:spectrum} does not exhaust all the possible values of the Minkowski spectrum, namely, that $\mathcal S_{d,q}$ can be strictly larger than $\{ q^{-(d+k)} : 0 \leq k \leq \lfloor \frac{d-1}{q}\rfloor \}$. Finally, we exhibit an explicit counterexample to Conjecture \ref{conj} for $q=4$ and $d=3$, a case not covered by our previous results, since $d < q$.

When $d=2$, we know from \cite[Theorem 1.29]{Sof25} that $\mathcal S_{2,q} = \{q^{-d}\}$ and this is consistent with our Theorem \ref{thm:main2}, since it states that there exists an unimodular lattice $\Lambda$ such that $\mu(\Lambda) = q^{-(d+\sum_{j=1}^m \lfloor \frac{d-1}{q^j} \rfloor)}$. In this case the sum $\sum_{j=1}^m \lfloor \frac{d-1}{q^j} \rfloor$ vanishes for every $q$ and $m$. However, for other choices of $d$ and $q$, the Minkowski function can 
attain several distinct values. Indeed, when $q=2$ and $d=3$, we have that $\sum_{j=1}^m \lfloor \frac{2}{2^j} \rfloor = 1$, for every $m \geq 1$ and consequently the lattice generated by
\[ \begin{pmatrix} 1 & 0 & x^{-m} \cr 0 & 1 & x^{-m} \cr 0 & 0 & 1 \end{pmatrix} \]
has Minkowski function equal to $2^{-4}$. Thus, $\{2^{-3}, 2^{-4}\} \subseteq \mathcal S_{3,2}.$ As another example, consider $q=2$ and $d=5$, Theorem \ref{thm:main2} shows that there exist unimodular lattices whose Minkowski function attains the values $2^{-7}$ and $2^{-8}$, when $m=1$ and for every $m \geq 2$, respectively. Moreover, Corollary \ref{cor:spectrum} ensures that the values $2^{-5}, 2^{-6}, 2^{-7}$ are contained in the Minkowski spectrum.

In Tables \ref{tab1} and \ref{tab2}, we summarize some values contained in the Minkowski spectrum using Theorem \ref{thm:main2} and Corollary \ref{cor:spectrum}.

\begin{table}[ht]
\centering
\renewcommand{\arraystretch}{1.2}
\begin{tabular}{|c|c|c|}
\hline
 $d$  & Theorem \ref{thm:main2}  & Corollary \ref{cor:spectrum}  \\ \hline
 3  & $2^{-4}$  & $2^{-3}, 2^{-4}$  \\ \hline
 4  & $2^{-5}$  & $2^{-4}, 2^{-5}$  \\ \hline
 5  &  $2^{-7}, 2^{-8}$ & $2^{-5}, 2^{-6}, 2^{-7}$  \\ \hline
 6  & $2^{-8}, 2^{-9}$  &  $2^{-6}, 2^{-7}, 2^{-8}$ \\ \hline
 7  & $2^{-10}, 2^{-11}$  & $2^{-7}, 2^{-8}, 2^{-9}, 2^{-10}$  \\ \hline
 8  & $2^{-11}, 2^{-12}$  & $2^{-8}, 2^{-9}, 2^{-10}, 2^{-11}$  \\ \hline
 9  & $2^{-13}, 2^{-15}, 2^{-16}$  & $2^{-9}, 2^{-10}, 2^{-11}, 2^{-12}, 2^{-13}$  \\ \hline
 10  &  $2^{-14}, 2^{-16}, 2^{-17}$ & $2^{-10}, 2^{-11}, 2^{-12}, 2^{-13}, 2^{-14}$  \\ \hline
\end{tabular}
\caption{Values contained in the Minkowski spectrum for $q=2$ and several values of $d$ obtained applying Theorem \ref{thm:main2} and Corollary \ref{cor:spectrum}.}
\label{tab1}
\end{table}

\begin{table}[ht]
\centering
\renewcommand{\arraystretch}{1.2}
\begin{tabular}{|c|c|c|}
\hline
   $d$  & Theorem \ref{thm:main2}  & Corollary \ref{cor:spectrum}   \\ \hline
  4  & $3^{-5}$  & $3^{-4}, 3^{-5}$ \\ \hline
 5  &  $3^{-6}$ & $3^{-5}, 3^{-6}$  \\ \hline
 6  &  $3^{-7}$ & $3^{-6}, 3^{-7}$  \\ \hline
 7  &  $3^{-9}$ & $3^{-7}, 3^{-8}, 3^{-9}$  \\ \hline
 8  & $3^{-10}$  & $3^{-8}, 3^{-9}, 3^{-10}$  \\ \hline
 9  &  $3^{-11}$ & $3^{-9}, 3^{-10}, 3^{-11}$  \\ \hline
 10 &  $3^{-13}, 3^{-14}$ & $3^{-10}, 3^{-11}, 3^{-12}, 3^{-13}$  \\ \hline
11  &  $3^{-14}, 3^{-15}$ & $3^{-11}, 3^{-12}, 3^{-13}, 3^{-14}$  \\ \hline
\end{tabular}
\caption{Values contained in the Minkowski spectrum for $q=3$ and several values of $d$ obtained applying Theorem \ref{thm:main2} and Corollary \ref{cor:spectrum}.}
\label{tab2}
\end{table}

We observe that our results do not necessarily provide all the values of the Minkowski spectrum. For example, we have the following result. 
\begin{Proposition} \label{prop:q2d3}
Consider the unimodular lattice $\Lambda$ generated by
\[ \begin{pmatrix}1&0&a\\0&1&b\\0&0&1\end{pmatrix}  \]
over $\mathbb F_2$, with $a=x^{-1}+x^{-4}$ and $b=x^{-1}+x^{-2}+x^{-3}$. Then, $\mu(\Lambda) = 2^{-5}$.
\end{Proposition}
\begin{proof}
For every $c = \sum_{j \geq 0} c_j x^j  \in \mathcal R$, let us define, as in the proof of Theorem \ref{thm:main3},
\[\bm\lambda(c) := (\{ac\},\{bc\},c) \in \Lambda.
\]
By Lemma \ref{lemma:red-u} and arguing as in the proof of Theorem \ref{thm:main3}, it is sufficient to consider vectors $\bm u \in (x^{-1}\mathcal{O})^3$, for which
\[ \inf_{\bm \lambda \in \Lambda} N(\bm u-\bm\lambda)= \inf_{c \in R} N(\bm u-\bm\lambda(c)).
\]
We have
\begin{equation}\label{eq:fractional-parts}
\begin{aligned}
    \{ac\} &= (c_0+c_3)x^{-1}+c_2x^{-2}
              +c_1x^{-3}+c_0x^{-4},\\
    \{bc\} &= (c_0+c_1+c_2)x^{-1}
              +(c_0+c_1)x^{-2}+c_0x^{-3}.
\end{aligned}
\end{equation}
Let us start to prove that $\mu(\Lambda) \leq 2^{-5}$. We write the first two coordinates of $\bm u$ as
\[
\begin{aligned}
    u_1 &= \alpha_1x^{-1}+\beta_1x^{-2}
           +\gamma_1x^{-3}+\delta_1x^{-4}+\ldots,\\
    u_2 &= \alpha_2x^{-1}+\beta_2x^{-2}
           +\gamma_2x^{-3}+\ldots.
\end{aligned}
\]
If $u_1$ and $\{ac\}$ agree in their first $k_1$ coefficients
and $u_2$ and $\{bc\}$ agree in their first $k_2$ coefficients,
then, for every $c \neq 0$,
\[
    N(\bm u-\bm\lambda(c)) \leq 2^{\deg c-2-k_1-k_2}.
\]
Hence, it is sufficient to find $c \neq 0$ such that
\begin{equation}\label{eq:prop11-condition}
    k_1+k_2 \geq \deg c+3,
\end{equation}
or $c=0$ such that $k_1+k_2 \geq 2$. We consider two cases.
\begin{itemize}
\item Assume $\beta_1=\alpha_2+\beta_2$. Let us consider $c=c_0+c_1x+c_2x^2+c_3x^3$, where
\[
    c_0=\beta_2+\gamma_1, \quad
    c_1=\gamma_1, \quad
    c_2=\beta_1, \quad
    c_3=\alpha_1+c_0.
\]
By \eqref{eq:fractional-parts}, we obtain
\[
\begin{aligned}
    \{ac\} &= \alpha_1x^{-1}+\beta_1x^{-2}
              +\gamma_1x^{-3}+c_0x^{-4},\\
    \{bc\} &= \alpha_2x^{-1}+\beta_2x^{-2}+c_0x^{-3}.
\end{aligned}
\]
Consequently, $k_1 \geq 3$ and $k_2 \geq 2$.
If $c_3=0$, then $\deg c \leq 2$ (or $c=0$) and we
immediately obtain $N(\bm u-\bm\lambda(c)) \leq 2^{-5}$.
Similarly, if $c_0=\delta_1$ or $c_0=\gamma_2$, then
$k_1+k_2 \geq 6$ and \eqref{eq:prop11-condition} holds.
Otherwise, since we are working over $\mathbb{F}_2$,
we necessarily have
\[
    \alpha_1=\delta_1=\gamma_2=1+c_0.
\]
In this case, we consider
\[
    c'=\alpha_1+(\beta_2+\alpha_1)x+\beta_1x^2.
\]
By \eqref{eq:fractional-parts}, we obtain
\[
\begin{aligned}
    \{ac'\} &= \alpha_1x^{-1}+\beta_1x^{-2}
               +(\beta_2+\alpha_1)x^{-3}+\alpha_1x^{-4},\\
    \{bc'\} &= \alpha_2x^{-1}+\beta_2x^{-2}
               +\gamma_2x^{-3}.
\end{aligned}
\]
Thus, $k_1+k_2 \geq 5$ and, since $c'$ has degree at most
two (or $c'=0$), we conclude that
\[
    N(\bm u-\bm\lambda(c')) \leq 2^{-5}.
\]

\item Assume $\beta_1 \neq \alpha_2+\beta_2$. If $\alpha_1=\alpha_2=0$, we take $c=0$, obtaining
$k_1+k_2 \geq 2$.
If $\alpha_1=\alpha_2=1$, then $\beta_1=\beta_2$.
Hence, taking $c=1$, the first coefficients of both
coordinates agree and at least one of the second coefficients
also agrees, yielding $k_1+k_2 \geq 3$. 
Therefore, we assume $\alpha_1 \neq \alpha_2$. If $\beta_1=0$, we take
\[
    c=\alpha_1+\gamma_1x.
\]
By \eqref{eq:fractional-parts}, we have $k_1 \geq 3$.
Moreover, if $\gamma_1=1$, then the coefficient of $x^{-1}$
in $\{bc\}$ is $\alpha_1+1=\alpha_2,$
and consequently $k_2 \geq 1$.
Hence, $k_1+k_2 \geq 4$ if $\deg c=1$, and
$k_1+k_2 \geq 3$ otherwise.
Finally, if $\beta_1=1$, then $\alpha_2=\beta_2$ and we take
\[
    c=\gamma_2+(\alpha_2+\gamma_2)x.
\]
By \eqref{eq:fractional-parts}, we have $k_2 \geq 3$.
Moreover, if $\alpha_2+\gamma_2=1$, then the coefficient
of $x^{-1}$ in $\{ac\}$ is $\gamma_2=\alpha_2+1=\alpha_1,$
and consequently $k_1 \geq 1$.
Hence, $k_1+k_2 \geq 4$ if $\deg c=1$, and
$k_1+k_2 \geq 3$ otherwise. Thus, also in this case, 
$$N(\bm u-\bm\lambda(c)) \leq 2^{-5}.$$
\end{itemize}
Now, we prove that $\mu(\Lambda) \geq 2^{-5}$ by considering
the vector
\[
    \bm u=(x^{-3}+x^{-4}+x^{-5},\,
       x^{-1}+x^{-5},\,x^{-1}).
\]
Since $N(\bm u)=2^{-5}$, it is sufficient to prove that
\[
    N(\bm u-\bm\lambda(c)) \geq N(\bm u)
\]
for every $c \neq 0$.
By \eqref{eq:fractional-parts}, we have
\[
\begin{aligned}
    u_1-\{ac\} &= (c_0+c_3)x^{-1}+c_2x^{-2}
                   +(1+c_1)x^{-3}+(1+c_0)x^{-4}+x^{-5},\\
    u_2-\{bc\} &= (1+c_0+c_1+c_2)x^{-1}
                   +(c_0+c_1)x^{-2}+c_0x^{-3}+x^{-5}.
\end{aligned}
\]
In particular, both differences have absolute value at least
$2^{-5}$. Moreover, since $c \neq 0$,
$|u_3-c|=2^{\deg c}.$

First, assume that $\deg c \geq 2$.
If $c_2=1$, then $|u_1-\{ac\}| \geq 2^{-2}.$
Otherwise, if $c_2=0$, the first two coefficients of
$u_2-\{bc\}$ cannot both vanish, since their sum is $1$.
Hence, $|u_2-\{bc\}| \geq 2^{-2}.$ Therefore, in both cases,
\[
    N(\bm u-\bm\lambda(c))\geq 2^2 \cdot 2^{-2} \cdot 2^{-5}
    =2^{-5}.
\]
Now, assume that $\deg c \leq 1$.
If $c_0=1$, then
\[
    |u_1-\{ac\}|=2^{-1}, \qquad
    |u_2-\{bc\}| \geq 2^{-2},
\]
and consequently
\[
    N(\bm u-\bm \lambda(c)) \geq 2^{-3}>2^{-5}.
\]
The only remaining case is $c=x$, for which
\[
    |u_1-\{ax\}|=2^{-4}, \qquad
    |u_2-\{bx\}|=2^{-2},
\]
yielding
\[
    N(\bm u-\bm \lambda(x))=2^{-5},
\]
which concludes the proof.
\end{proof}

In the next proposition, we also provide a specific example of a lattice with $d < q$ whose Minkowski function is less than $q^{-d}$. 

\begin{Proposition}
Consider the unimodular lattice $\Lambda$ generated by
\[  \begin{pmatrix}    1&0&\theta_1\\    0&1&\theta_2\\    0&0&1
  \end{pmatrix}.
\]
over $\mathbb F_4 = \mathbb F_2(\omega)$, with $\omega^2+\omega+1=0$ and
\begin{equation}\label{eq:theta4}
\begin{aligned}
  \theta_1&=(\omega+1)(x^{-1}+x^{-2}+x^{-4})+\omega(x^{-5}+x^{-6})\\
  \theta_2&=x^{-1}+\omega(x^{-2}+x^{-3}+x^{-4}+x^{-6})+(\omega+1)x^{-5}
\end{aligned}.
\end{equation}
Then $\mu(\Lambda) = 4^{-4}$
\end{Proposition}
\begin{proof}
We will proceed in a similar way to the proofs of Theorem \ref{thm:main3} and Proposition \ref{prop:q2d3}. 

For every $c\in \mathcal R$, let us define
\[
    \bm\lambda(c):=(\{\theta_1c\},\{\theta_2c\},c)\in\Lambda.
\]
By Lemma \ref{lemma:red-u} and arguing as in the proof of Theorem \ref{thm:main3}, it is sufficient
to consider vectors $\bm u\in(x^{-1}\mathcal O)^3$ and
polynomials $c\in \mathcal R$ of degree less than $6$ (including $c=0$). Let us write
\[
    u_1=\sum_{j\geq1}A_jx^{-j},\qquad
    u_2=\sum_{j\geq1}B_jx^{-j},
\]
and denote by $\theta_{i,k}$ the coefficient of $x^{-k}$
in $\theta_i$, with $\theta_{i,k}=0$ for $k>6$.
Given $c=\sum_{j=0}^n c_jx^j\in \mathcal R$, we have
\[
    \{\theta_i c\}
    =\sum_{k=1}^6\left(\sum_{j=0}^n
    c_j\theta_{i,k+j}\right)x^{-k},\qquad i=1,2.
\]
If $u_1$ and $\{\theta_1c\}$ agree in their first $r$
coefficients and $u_2$ and $\{\theta_2c\}$ agree in their
first $s$ coefficients, then, for $c\neq0$,
\[
    N(\bm u-\bm \lambda(c))\leq 4^{\deg c-r-s-2}.
\]
Thus, in order to prove that $\mu(\Lambda)\leq4^{-4}$,
it is sufficient to find $c\neq0$ such that
$r+s\geq\deg c+2$, or $c=0$ such that $r+s\geq1$.
If $A_1=0$ or $B_1=0$, we immediately obtain the desired
bound by taking $c=0$. Hence, we can assume that
$A_1,B_1\neq0$. For every $0\leq r\leq3$ and
$0\leq s\leq4$, with $r+s\geq2$, let us consider
the following linear system in the
unknowns $c_0,\ldots,c_n$, where $n=r+s-2$:
\begin{equation}\label{eq:system}
    \begin{cases}
        \displaystyle\sum_{j=0}^n c_j\theta_{1,k+j}=A_k,
        & 1\leq k\leq r,\\[4pt]
        \displaystyle\sum_{j=0}^n c_j\theta_{2,k+j}=B_k,
        & 1\leq k\leq s.
    \end{cases}
\end{equation}
Clearly, if at least one of these systems is consistent,
then the corresponding polynomial $c$ satisfies
$N(u-\lambda(c))\leq4^{-4}$. Without loss of generality we can assume that $A_1=1$. Suppose that all the systems \eqref{eq:system}, with $0\leq r,s\leq3$ and $r+s\geq2$, do not have solutions. The inconsistency for $r=s=1$ implies that $B_1\in\{1,\omega^2\}$. The inconsistency of the systems with $r,s\leq2$ leaves only two possible choices of $(A_2,B_2)$ for each value of $B_1$. Considering also the remaining systems with
$r,s\leq3$, straightforward row reduction yields only
the following two possibilities:
\[
    (A_1,A_2,A_3,B_1,B_2,B_3)\in
    \big\{
        (1,0,\omega,1,1,\omega^2),
        (1,\omega^2,\omega^2,\omega^2,0,\omega^2)
    \big\}.
\]
In either case, it can be directly checked that the four
systems for $s=4$ and $r=0,1,2,3$ have solutions for four distinct values of $B_4$, respectively. Since $B_4\in\mathbb F_4$, at least one of these systems is necessarily consistent. Therefore, for every $\bm u\in(x^{-1}\mathcal O)^3$, there exists $c\in \mathcal R$ such that $N(\bm u-\bm \lambda(c))\leq4^{-4}$, yielding
$\mu(\Lambda)\leq4^{-4}$.

Now, we prove $\mu(\Lambda) \geq 4^{-4}$ by considering the
vector
\[
    \bm u=(x^{-2}+x^{-7}, x^{-1}+x^{-2}+x^{-3}+x^{-7}, x^{-1}),
\]
for which $N(\bm u)=4^{-4}$. Given a nonzero polynomial
$c\in \mathcal R$ with $n=\deg c<6$, let $r$ and $s$ be the
numbers of consecutive initial coefficients that agree
in $u_1$ and $\{\theta_1c\}$, and in $u_2$ and
$\{\theta_2c\}$, respectively. Since the fractional parts
of $\theta_1c$ and $\theta_2c$ have zero coefficient
of $x^{-7}$, we have $r,s\leq6$ and
\[
    N(\bm u-\bm \lambda(c))=4^{n-r-s-2}.
\]
Hence, it is sufficient to show that $r+s\leq n+2$.
Assume, by contradiction, that $r+s\geq n+3$.
Then there exist $0\leq r'\leq r$ and $0\leq s'\leq s$
such that $r'+s'=n+3$ and the system
\eqref{eq:system}, with $r',s'$ in place of $r,s$
and $n$ fixed, is consistent for
\[
    (A_1,\ldots,A_6)=(0,1,0,0,0,0),\qquad
    (B_1,\ldots,B_6)=(1,1,1,0,0,0).
\]
However, using the explicit expressions of $\theta_1$
and $\theta_2$, direct row reduction shows that, for
every $0\leq n\leq5$ and every $0\leq r',s'\leq6$
with $r'+s'=n+3$, the coefficient matrix of this system
has rank $n+1$, whereas the augmented matrix has rank
$n+2$. Thus, the system is inconsistent, a contradiction.
Consequently,
\[
    N(\bm u-\bm \lambda(c))\geq4^{-4}=N(\bm u)
\]
for every nonzero $c\in \mathcal R$ of degree less than $6$.
This proves that $\mu(\Lambda)\geq4^{-4}$ and completes
the proof.
\end{proof}

Considering the above examples and the results of the previous section, we have formulated the following conjecture and problem for the Minkowski spectrum.

\begin{Conjecture}
For every prime power $q$ and every $d\ge2$, if
$q^{-(d+k)}\in\mathcal S_{d,q}$ for some integer $k\ge0$, then
$q^{-(d+j)}\in\mathcal S_{d,q}$ for every integer $0\le j\le k.$
\end{Conjecture}

\begin{Problem}
For every prime power $q$ and every integer $d\geq 2$,
determine whether
\[
    \sup\{k\in\mathbb Z_{\geq 0}:
    q^{-(d+k)}\in S_{d,q}\}
\]
is finite and, if so, determine its exact value.
\end{Problem}

\end{document}